\documentclass[smallextended]{svjour3}
\smartqed 
\usepackage{graphicx} 
\usepackage{multirow}
\usepackage{pgfplots, pgfplotstable, tikz}
\usetikzlibrary{positioning}
\usepackage[T1]{fontenc}
\usepackage{siunitx}
\usepackage{enumitem}
\usepackage{amsmath,amsfonts,mathtools}
\usepackage{amssymb}
\usepackage{multirow}
\usepackage{hhline}
\usepackage{colortbl}
\usepackage{diagbox} 
\usepackage{makecell} 
\usepackage{slashbox}
\usepackage{booktabs}
\usepackage{subcaption}
\usepackage{derivative}
\usepackage{algpseudocode}
\usepackage{csvsimple}
\usepackage[linesnumbered,lined,commentsnumbered]{algorithm2e}
\usepackage[usenames,dvipsnames,svgnames]{xcolor}

\newcommand{\mc}{\mathrm{i}}
\DeclareMathOperator{\diag}{diag}

\usepackage{listings}
\usepackage{subdepth} 
\newcommand{\B}[1]{\mbox{\boldmath $#1$}}
\newcommand\upi{\mathrm{i}}
\newcommand\upe{\mathrm{e}}

\title{On the Wave Equation on Networks  with Nonlocal Boundary  Conditions}
\author{Luca Gemignani}
\institute{L. Gemignani \at
              Dipartimento di Informatica, Universit\`a di Pisa \\
              Largo B. Pontecorvo 3, 56127, Pisa, Italy
              \email{luca.gemignani@unipi.it}           
}

\date{}

\begin{document}

\maketitle
\begin{abstract}
    We study the wave equation on a network, $\mathbf{u}'' = -\mathcal L\mathbf{u}$, where $\mathcal L$ is a graph Laplacian, supplemented with nonlocal conditions that prescribe the mean value of the solution over a time interval. By decoupling the equation into two first-order problems, we derive an explicit representation of the solution as a series whose coefficients are obtained by solving shifted linear systems with the matrix $\mathcal L$. We propose a trigonometric acceleration technique that substantially speeds up the convergence of this series away from the endpoints of the time interval, so that accurate approximations are obtained by solving only a few shifted systems. For large networks, these systems are solved efficiently by means of rational Krylov methods. Numerical experiments on synthetic networks, including a simplified model of disinformation spreading, confirm the effectiveness of the resulting algorithm. Finally, the same approach is used to compute a basis of the kernel of the Laplacian matrix, which reflects the connected-component structure of the graph.
\end{abstract}

\section{Introduction}
Evolution problems with integral conditions have been extensively studied in the modeling of diffusion processes, moisture transfer, heat conduction, population dynamics, and demographic problems.   More recently, evolution equations on networks have been used to describe the phenomenon whereby inter-user influence propagates through the network at a finite speed \cite{Aida1,aida2}. In this paper we consider the wave equation: 
\begin{eqnarray}\label{abstractproblem}
 &&\odv[2]{\mathbf{u}}{t} = -\mathcal L \mathbf{u} , \quad 0\leq t \leq T,   \label{lab1} 
\end{eqnarray}
where $\mathbf{u} \colon [0,T]\rightarrow \mathbb R^N$ is a vector-valued function  and $\mathcal L \in \mathbb R^{N\times N}$  is a possibly singular positive semidefinite matrix.  In applications of interest, $\mathcal L$ is the Laplacian matrix associated with an undirected graph.

The second-order differential equation \eqref{lab1} can be reduced to a first-order differential system in several ways.  If $\mathbf{y}(t)\colon =\displaystyle\odv{\mathbf{u}}{t}$, then \eqref{lab1} 
is equivalent  to the first-order system: 
\begin{eqnarray}\label{ll2}
&\displaystyle\odv*{\left[ \begin{array}{ll}\mathbf{u} \\ \mathbf{y} \end{array}\right]}{t} = \left[\begin{array}{cc} 0 & I \\ -\mathcal L & 0 \end{array}\right]  \left[ \begin{array}{ll}\mathbf{u} \\ \mathbf{y} \end{array}\right], \quad 0\leq t \leq T.
\end{eqnarray}
Alternatively, the general solution of \eqref{lab1} can be reconstructed by first solving 
\begin{equation}\label{ll21}
    \left\{ \begin{array}{ll} \upi \displaystyle\odv{\mathbf{u^+}}{t} =\sqrt{\mathcal L} \mathbf{u^+}(t)\\
    [5pt] 
    -\upi \displaystyle\odv{\mathbf{u^-}}{t} =\sqrt{\mathcal L} \mathbf{u^-}(t)
    \end{array}\right.
\end{equation}
and then setting 
\begin{equation}\label{ll3}
\mathbf{u}(t)\colon =\mathbf{u^+}(t) + \mathbf{u^-}(t), \quad 0\leq t \leq T.
\end{equation}
In network and distributed models, $\mathbf{u_i^+}(t)$ and  $\mathbf{u_i^-}(t)$   can describe two kinds of states of node $i$ at time $t$.  For instance, in a classical model of disinformation diffusion  in social networks, $\mathbf{u_i^+}(t)$ represents the forward-moving disinformation front invading unexposed areas of the network.  Conversely, $\mathbf{u_i^-}(t)$ describes the reflected (backward) wave triggered when fake news encounters resistant communities or fact-checkers.

To determine the solutions  of  \eqref{ll21} uniquely, we need to supplement the system with initial or boundary conditions. 
Classically, one considers initial conditions that prescribe the value of the solution at time $t = 0$. In this work, we are interested in analyzing the dynamics of the system in the presence of nonlocal conditions that prescribe the mean value of the solution over a time interval. More specifically,  we consider the  differential problem 
\begin{equation}\label{abstractproblemnew}
\left\{ \begin{array}{ll}
 \pm \upi \displaystyle\odv{\mathbf{u^\pm }}{t} = \sqrt{\mathcal L} \mathbf{u^\pm } , \quad 0\leq t \leq T,   
  \\
  [9pt] 
  \displaystyle\frac{1}{T}\displaystyle \int_0^T \mathbf{u^\pm }(t) \,\mathrm{d} t = \mathbf{g^\pm}. \end{array}\right.
\end{equation}
This mathematical problem  falls within the scope of inverse problems or optimal control problems for hyperbolic differential equations on graphs (or networks). In this setting, the typical objective is to uniquely determine the complete state of the system (for example, the initial conditions) or to identify unknown parameters (such as potential coefficients or the network topology), using as data the time-averaged value of the wave field on each edge or node over the interval $[0, T]$.  In a disinformation model, imposing conditions on the time-averaged values at the nodes shifts the focus from volatile instantaneous spikes to the long-term behavior of the network in the presence of hubs (influencers) and persistent fact-checkers, depending on the network topology.

Since the equations of the system  \eqref{abstractproblemnew} are decoupled, we can restrict attention to the first-order system 
\begin{equation}\label{abstractproblemnewnew}
\left\{ \begin{array}{ll}
  \displaystyle\odv{\mathbf{x }}{t} = \sigma \sqrt{\mathcal L} \mathbf{x} , \quad 0\leq t \leq T,   \quad \sigma \in \{\pm \upi\}, 
  \\
  [9pt] 
  \displaystyle\frac{1}{T}\displaystyle \int_0^T \mathbf{x}(t) \,\mathrm{d} t = \mathbf{g}\in \mathbb C^N. \end{array}\right.
\end{equation}

The aim of this work is to investigate the theoretical and computational properties of problem \eqref{abstractproblemnewnew}.   Rational approximations of the solution of \eqref{abstractproblemnewnew} have recently been presented in the literature \cite{Boito,Boito1,Boito2025}.  We study the adaptation of this sequence of approximants to the numerical solution of the wave equation supplemented with non-local integral-type conditions. We describe both the theoretical derivation of the numerical approximation scheme and the details of its practical implementation. We propose an acceleration technique that speeds up the convergence of the sequence in a large region of the time interval, away from the endpoints.  The computation of the rational approximations requires solving a sequence of shifted linear systems for the matrix $(\sqrt{\mathcal L})^2=\mathcal L$. Considering that in the applications of interest $\mathcal L$  can be very large, these systems can be solved efficiently by employing suitable adaptations of the rational Krylov method.  Some numerical results are shown to confirm the efficiency of the resulting algorithm  on some sample problems. Furthermore, the proposed numerical approximation scheme  for  \eqref{abstractproblemnewnew} is exploited to characterize the kernel of the matrix $\mathcal L$, which directly reflects the topology and connection structure of the network.

The paper is organized as follows. In Section \ref{theory},  we provide the theoretical derivation  for an algorithm designed for the numerical approximation of the solution to the wave equation with non-local boundary conditions. Section  \ref{numerics}  discusses the practical implementation of this algorithm and presents the results of numerical experiments that confirm its efficiency. In Section \ref{kernelsect}, we apply the results to the characterization of the kernel of the graph Laplacian matrix. Finally, conclusions and future work are discussed in Section \ref{end}.

\section{Theoretical Derivation of the Algorithm}\label{theory}

It is well known that the solution of \eqref{abstractproblemnewnew} can be expressed as 
\begin{eqnarray}\label{solution}
\mathbf{x}(t)=f_t(\sigma \sqrt{\mathcal L})\mathbf{g}, \quad  f_t(x)=\frac{T x  \upe^{ t x }}{\upe^{T x}-1}
\end{eqnarray}

Note that $f_t(x)$ is a meromorphic function  with domain 
 $x \in \mathbb{C} \setminus (\{0\} \cup  \Delta)$, where $\Delta=\displaystyle\frac{1}{T} \{ \pm 2\pi \mc, \pm 4 \pi \mc, \ldots\}$.  The singularity at zero can be removed by setting 
 $f_t(0)=1$.  The extended function is thus defined over $\mathbb C\setminus \Sigma$, where $\Sigma$ is the set of poles. 

The following result provides the basis for the design of numerical schemes for approximating the solution $\mathbf{u}(t)$ of 
\eqref{abstractproblemnewnew}    \cite{Boito,Boito1,Boito2025}. 

\begin{theorem}\label{main}
Assume that none of the complex numbers
$$
\mu_k= \frac{2 \pi \upi k}{T},\quad k=\pm1,\pm2,\dots
$$
belongs to the spectrum of $\sigma \sqrt{\mathcal L}$.
Then the problem \eqref{abstractproblemnewnew} has a unique solution, which is given by the formula
\begin{equation}\label{base}
\mathbf x(t)=\mathbf g+\sigma (t-\displaystyle\frac{T}{2}) \sqrt{\mathcal L} \mathbf g +2\left(\sum_{k=1}^{\infty}\Sigma_k \sqrt{\mathcal L} \mathbf g\cos(2 \pi k \displaystyle\frac{t}{T}) +
\sigma \sum_{k=1}^{\infty}\Upsilon_k\sqrt{\mathcal L} \mathbf g\sin(2 \pi k \frac{t}{T})\right)
\end{equation}
with
\begin{equation}\label{shiftsys}
\left\{ \begin{array}{ll}
\Sigma_k=\sqrt{\mathcal L}\left(\mathcal L- \displaystyle\frac{4 \pi^2  k^2  I}{T^2} \right)^{-1},\\
\Upsilon_k=\displaystyle\frac{T}{2 \pi k} \mathcal L\left(\mathcal L- \displaystyle\frac{4 \pi^2  k^2  I}{T^2} \right)^{-1} 
\end{array}\right. \quad k=1,2,\dots.
\end{equation}
\end{theorem}
A convergence analysis of the approximations of the discretized solution provided by Theorem \ref{main} is  given in \cite{Aceto2025ER}.  Let us set 
\[
 q_t(w)=1+(t-\displaystyle\frac{T}{2})w,
\]
and 
\[
 s_t(w)=2\left(\sum_{k=1}^{\infty}\displaystyle\frac{w^2}{w^2 +\displaystyle\frac{4 \pi^2  k^2  }{T^2}} \cos(2 \pi k \displaystyle\frac{t}{T}) +
\sum_{k=1}^{\infty}\displaystyle\frac{T}{2 \pi k} \displaystyle\frac{w^3}{w^2 +\displaystyle\frac{4 \pi^2  k^2  }{T^2}} \sin(2 \pi k \frac{t}{T})\right)
\]
so that 
\[
\mathbf x(t)=f_t(\sigma \sqrt{\mathcal L})\mathbf{g}=q_t(\sigma \sqrt{\mathcal L})\mathbf{g} + s_t(\sigma \sqrt{\mathcal L})\mathbf{g}.
\]
Then, let $s_{t, \ell}(w)$ be the truncation of $s_t(w)$ to the first $\ell$ terms, i.e., 
\[
 s_{t, \ell}(w)=2\left(\sum_{k=1}^{\ell}\displaystyle\frac{w^2}{w^2 +\displaystyle\frac{4 \pi^2  k^2  }{T^2}} \cos(2 \pi k \displaystyle\frac{t}{T}) +
\sum_{k=1}^{\ell}\displaystyle\frac{T}{2 \pi k} \displaystyle\frac{w^3}{w^2 +\displaystyle\frac{4 \pi^2  k^2  }{T^2}} \sin(2 \pi k \frac{t}{T})\right). 
\]
The approximation  $f_{t, \ell}(w)$ of $f_t(w)$ is 
\[
f_{t, \ell}(w)\colon =q_t(w)+  s_{t, \ell}(w)
\]
with  the  associated functional residual 
\[
 r_{t, \ell}(w)=f_t(w)-f_{t, \ell}(w).
\]
We have:
\begin{theorem}[\cite{Aceto2025ER}]\label{convth}
For all $w \in \mathbb C\setminus \Sigma$ the following estimate holds
\begin{equation}\label{limit}
  \lim_{\ell \rightarrow +\infty} \sqrt{\ell} \left(\int_0^T|r_{t, \ell}(w)|^2 \mathrm{d} t \right)^{1/2}=    |w| \frac{\sqrt{2} }{2\pi}.
\end{equation}
\end{theorem}
This theorem shows that the convergence is sublinear. To overcome this issue, a suitable acceleration technique based on trigonometric manipulations was introduced in \cite{Aceto2025ER}. Hereafter we discuss  the adaptation of both Theorem  \ref{main} and this acceleration scheme to the solution of the wave equation \eqref{abstractproblem} when it is supplemented with non-local integral-type conditions. 
\begin{theorem}\label{main1}
Consider the non-local wave problem 
\begin{equation}\label{wavenl}
\left\{ \begin{array}{ll}
  \displaystyle\odv[2]{\mathbf{u}}{t} = -\mathcal L \mathbf{u} , \quad 0\leq t \leq T,    \\
  \displaystyle\frac{1}{T}\displaystyle \int_0^T \mathbf{u}(t) \,\mathrm{d} t = \mathbf{g_1}\in \mathbb R^N. \end{array}\right.
\end{equation}
where $\mathbf{u} \colon [0,T]\rightarrow \mathbb R^N$ is a vector-valued function, $\mathbf{f} \in \mathbb R^N$ and $\mathcal L \in \mathbb R^{N\times N}$  is a singular positive semidefinite matrix. 
Assume that none of the complex numbers
$$
\mu_k= \frac{2 \pi  \upi  k}{T},\quad k=\pm1,\pm2,\dots
$$
belongs to the spectrum of $\pm \upi \sqrt{\mathcal L}$.
Then,  for any $\mathbf{g_2}\in \mathbb R^N $  there is a unique associated solution of \eqref{wavenl}, which is given by the formula
\begin{equation}\label{basewnl}
\mathbf u(t)=\mathbf{g_1}+(t-\displaystyle\frac{T}{2}) \sqrt{\mathcal L} \mathbf{g_2} +2 \left(\sum_{k=1}^{\infty}\Sigma_k \sqrt{\mathcal L} \mathbf{g_1}\cos(2 \pi k \displaystyle\frac{t}{T}) +
\sum_{k=1}^{\infty}\Upsilon_k\sqrt{\mathcal L} \mathbf {g_2}\sin(2 \pi k \frac{t}{T})\right)
\end{equation}
with $\Sigma_k$ and $\Upsilon_k$ defined as in \eqref{shiftsys}.
\end{theorem}
\begin{proof}
By Theorem \ref{main}, the unique solutions  of \eqref{abstractproblemnew} with $\mathbf g= \mathbf{g_1} +\upi \mathbf{g_2}$  satisfy 
\begin{eqnarray*}
\mathbf u^+(t)&=&\left(I +2 \sum_{k=1}^{\infty}\Sigma_k \sqrt{\mathcal L} \cos(2 \pi k \displaystyle\frac{t}{T})\right)( \mathbf{g_1} +\upi \mathbf{g_2})\\
&+& \left((t-\displaystyle\frac{T}{2}) \sqrt{\mathcal L} +2\sum_{k=1}^{\infty}\Upsilon_k\sqrt{\mathcal L} \mathbf {g_2}\sin(2 \pi k \frac{t}{T})\right)(\mathbf{g_2} -\upi \mathbf{g_1})
\end{eqnarray*}
and $\mathbf u^-(t)=\overline{\mathbf u^+(t)}$. 

Therefore,  $\mathbf{u}(t)\colon =\displaystyle \frac{\mathbf u^+(t) +\mathbf u^-(t)}{2}$ solves \eqref{wavenl} and verifies  \eqref{basewnl}.
\end{proof}

 The convergence of the series \eqref{basewnl} can be accelerated by exploiting the properties of trigonometric functions. The derivation proceeds  as  follows.  For an initial approximation 
 $\mathbf{u}_\ell(t)$ of $\mathbf{u}(t)$ given by 
 \[
 \mathbf{u}_\ell(t)=\mathbf{g_1}+(t-\displaystyle\frac{T}{2}) \sqrt{\mathcal L} \mathbf{g_2} +2 \left(\sum_{k=1}^{\ell}\Sigma_k \sqrt{\mathcal L} \mathbf{g_1}\cos(2 \pi k \displaystyle\frac{t}{T}) +
\sum_{k=1}^{\ell}\Upsilon_k\sqrt{\mathcal L} \mathbf {g_2}\sin(2 \pi k \frac{t}{T})\right)
 \]
 the residual can be  written as 
 \[
 \mathbf{u}(t) -\mathbf{u}_\ell(t)=\mathbf r_{t, \ell}(\sqrt{\mathcal L})
 \]
 where 
\begin{eqnarray*} 
\mathbf  r_{t, \ell}(w) = 2\sum_{k=\ell+1}^{+\infty}
\gamma_k^{(0)} \mathbf{g_1} \cos(2 \pi k \displaystyle\frac{t}{T})+ \delta_k^{(0)} \mathbf{g_2}\sin(2 \pi k \displaystyle\frac{t}{T})
\end{eqnarray*}
with  
\[
\gamma_k^{(0)}=\displaystyle\frac{w^2}{w^2 -\displaystyle\frac{4 \pi^2  k^2  }{T^2}}, \quad \delta_k^{(0)}=\displaystyle\frac{T}{2 \pi k} \displaystyle\frac{w^3}{w^2 -\displaystyle\frac{4 \pi^2  k^2  }{T^2}}.
\]
Using the standard trigonometric identities 
\[
2 \cos(2 \pi k \displaystyle\frac{t}{T}) \cos(2 \pi \displaystyle\frac{t}{T}) =\cos(2 \pi (k+1) \displaystyle\frac{t}{T})+\cos(2 \pi (k-1) \displaystyle\frac{t}{T}), \qquad k\geq 1, 
\]
and 
\[
2 \sin(2 \pi k \displaystyle\frac{t}{T}) \cos (2 \pi \displaystyle\frac{t}{T}) =\sin(2 \pi (k+1) \displaystyle\frac{t}{T})+\sin(2 \pi (k-1) \displaystyle\frac{t}{T}), \qquad k\geq 1, 
\]
it follows that,   for $0<t<T$,  with $\mathcal I_t= 2-2\cos(2 \pi \displaystyle\frac{t}{T}) $, 
\begin{eqnarray*} \label{relA}
\mathcal I_t \mathbf r_{t, \ell}(w) = 2\left(p_t^{(0)}\mathbf{g_1} + q_t^{(0)} \mathbf{g_2}+\displaystyle\sum_{k=\ell+2}^{+\infty} \gamma_{k}^{(1)}\mathbf{g_1}\cos(2 \pi k \displaystyle\frac{t}{T}) +\delta_{k}^{(1)}\mathbf{g_2}\sin(2 \pi k \displaystyle\frac{t}{T})\right), 
\end{eqnarray*}
where 
\[
p_t^{(0)}= \gamma_{\ell+1}^{(0)}\left(2 \cos(2 \pi (\ell+1) \displaystyle\frac{t}{T}) - \cos(2 \pi \ell \displaystyle\frac{t}{T})\right) -\gamma_{\ell+2}^{(0)}  \cos(2 \pi (\ell +1) \displaystyle\frac{t}{T})
\]
\[
q_t^{(0)}= \delta_{\ell+1}^{(0)}\left( 2 \sin(2 \pi (\ell+1) \displaystyle\frac{t}{T}) - \sin(2 \pi \ell \displaystyle\frac{t}{T})\right) -\delta_{\ell+2}^{(0)}  \sin(2 \pi (\ell +1) \displaystyle\frac{t}{T}) 
\]
and, moreover, 
\begin{equation} \label{gammak1}
  \gamma_{k}^{(1)}=-\gamma_{k-1}^{(0)}+ 2 \gamma_{k}^{(0)}  -\gamma_{k+1}^{(0)}.  
\end{equation}
\begin{equation} \label{deltak1}
    \delta_{k}^{(1)}=-\delta_{k-1}^{(0)}+ 2 \delta_{k}^{(0)}  - \delta_{k+1}^{(0)}.
\end{equation}
Note that $-\gamma_{k}^{(1)}$  and $-\delta_{k}^{(1)}$  in \eqref{gammak1} and \eqref{deltak1} are  the classical approximations  of the second derivative of the functions $f_1(x)$ and $f_2(x)$, respectively,  with 
\[
f_1(x)=\displaystyle\frac{w^2}{w^2 -\displaystyle\frac{4 \pi^2  x^2  }{T^2}}, \quad f_2(x)=\displaystyle\frac{T}{2 \pi x} \displaystyle\frac{w^3}{w^2 -\displaystyle\frac{4 \pi^2  x^2  }{T^2}}
\]
over the grid $x_k=k$, $k\geq N+2$. By Taylor expansion we deduce that 
\begin{equation}\label{taylor}
f_1''(k) + \gamma_{k}^{(1)} = -\frac{2 f_1^{(\mathrm{\romannumeral 4})}(\xi_k)}{4!}, \qquad k-1\leq \xi_k\leq k+1, 
\end{equation}
and similarly for $\delta_{k}^{(1)}$, which implies 
\begin{eqnarray}  \label{gammaak1stima}
\gamma_{k}^{(1)}/ \gamma_{k}^{(0)}={\mathcal{O}}\left(\displaystyle {k^{-2}}\right), \quad 
\delta_{k}^{(1)}/\delta_{k}^{(0)} ={\mathcal{O}}\left(\displaystyle {k^{-2}}\right).
 \end{eqnarray}
 The procedure can be iterated, yielding an effective acceleration scheme in regions away from the endpoints.  For any integer $m\ge 1$ we define   
\[
\Gamma_{t, \ell, m}(w)= \sum_{j=\ell+1}^{\ell+m}\frac{\gamma_{j}^{(j-\ell-1)}\left[ 2 \cos(2 \pi j\displaystyle\frac{t}{T} ) - \cos(2 \pi (j-1)\displaystyle\frac{t}{T} )\right] -\gamma_{j+1}^{(j-\ell-1)} \cos(2 \pi j\displaystyle\frac{t}{T})}{(2-2 \cos (2\pi \displaystyle\frac{t}{T}))^{j-\ell}}
\]
and 
\[
\Delta_{t, \ell, m}(w)= \sum_{j=\ell+1}^{\ell+m} \frac{\delta_{j}^{(j-\ell-1)}\left[ 2 \sin(2 \pi j \displaystyle\frac{t}{T}) - \sin(2 \pi (j-1) \displaystyle\frac{t}{T})\right]  -\delta_{j+1}^{(j-\ell-1)} \sin(2 \pi j\displaystyle\frac{t}{T})}{(2-2 \cos (2\pi \displaystyle\frac{t}{T}))^{j-\ell}}
\]
with
\[
\left\{ \begin{array}{ll}
\gamma_k^{(0)}=\displaystyle\frac{w^2}{w^2 -\displaystyle\frac{4 \pi^2  k^2  }{T^2}}\\
\gamma_{k}^{(j)}=-\gamma_{k-1}^{(j-1)}+ 2 \gamma_{k}^{(j-1)} - \gamma_{k+1}^{(j-1)}, \quad j \ge 1, 
\end{array}\right.
\]
and 
\[
\left\{ \begin{array}{ll}
\delta_k^{(0)}=\displaystyle\frac{T}{2 \pi k} \displaystyle\frac{w^3}{w^2 -\displaystyle\frac{4 \pi^2  k^2  }{T^2}} \\
\delta_{k}^{(j)}=-\delta_{k-1}^{(j-1)}+ 2 \delta_{k}^{(j-1)} -  \delta_{k+1}^{(j-1)}, \quad j \ge 1.
\end{array}\right.
\]
The resulting  approximation $\mathbf u_{\ell,m}(t)$ of $\mathbf u(t)$ is  given by 
\begin{equation}\label{appf}
\mathbf u_{\ell,m}(t)= \mathbf u_\ell(t)+ 2\left(\Gamma_{t, \ell, m}(\sqrt{\mathcal L}) \mathbf {g_1} + \Delta_{t, \ell, m}(\sqrt{\mathcal L})\mathbf {g_2}\right). 
\end{equation}
For $m=0$, the approximation reduces to the scheme without acceleration.  
Computing $\mathbf u_\ell(t)$ amounts to solving  $\ell$   shifted linear systems \eqref{shiftsys}.  
The evaluation of the correction $2\Gamma_{t, \ell, m}(\sqrt{\mathcal L})\mathbf{g_1} + 2 \Delta_{t, \ell, m}(\sqrt{\mathcal L})\mathbf{g_2}$  reduces to the computation of the quantities
 \begin{equation*} \label{quantitagamma}
    \gamma_{\ell+1}^{(0)}(\sqrt{\mathcal L})\mathbf{g_1}, \gamma_{\ell+2}^{(0)}(\sqrt{\mathcal L})\mathbf{g_1}, \gamma_{\ell+2}^{(1)}(\sqrt{\mathcal L})\mathbf{g_1}, \gamma_{\ell+3}^{(1)}(\sqrt{\mathcal L})\mathbf{g_1}, \ldots, \gamma_{\ell+m+1}^{(m-1)}(\sqrt{\mathcal L})\mathbf{g_1} \end{equation*}
 and 
  \begin{equation*} \label{quantitadelta}
 \delta_{\ell+1}^{(0)}(\sqrt{\mathcal L})\mathbf{g_2}, \delta_{\ell +2}^{(0)}(\sqrt{\mathcal L})\mathbf{g_2}, \delta_{\ell+2}^{(1)}(\sqrt{\mathcal L})\mathbf{g_2}, \delta_{\ell+3}^{(1)}(\sqrt{\mathcal L})\mathbf{g_2}, \ldots, \delta_{\ell+m+1}^{(m-1)}(\sqrt{\mathcal L})\mathbf{g_2}.
  \end{equation*}
 All these quantities can be obtained from 
 $\gamma_{\ell+j}^{(0)}(\sqrt{\mathcal L})\mathbf{g_1}$ and $\delta_{\ell+j}^{(0)}(\sqrt{\mathcal L})\mathbf{g_2}$, $0\leq j\leq 2m$, through recurrence relations. 
 The computation can be described by a ternary  tree constructed bottom-up. Computing the initial nodes requires solving $2m+1$  shifted  linear systems \eqref{shiftsys}. Therefore, the overall evaluation of $\mathbf u_{\ell,m}(t)$ reduces to solving $O(\ell +m)$ shifted linear systems of the form \eqref{shiftsys}.  In the next section we discuss how this task can be performed efficiently using a combination of Krylov  methods and fast direct solvers. 
 
\begin{figure}
\centering
\includegraphics[width=\linewidth]{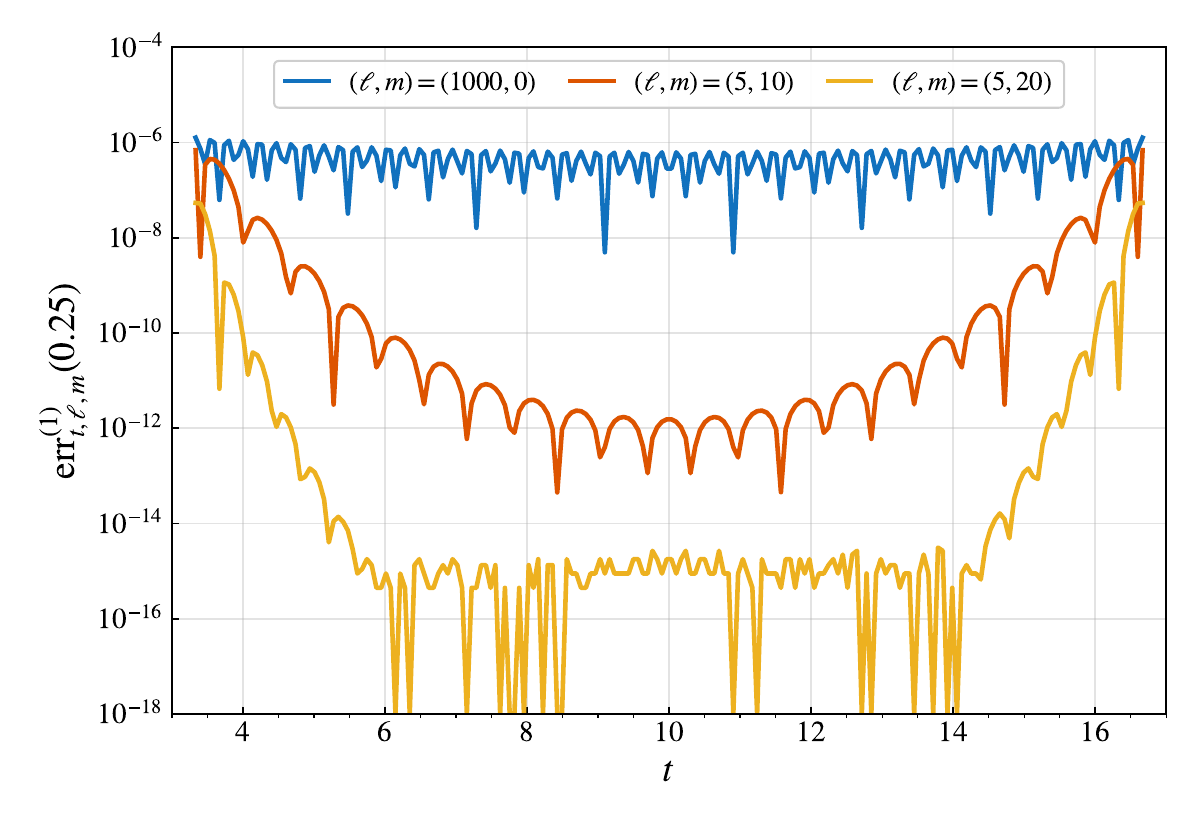}
\caption{Absolute error function for $f_{c}(t, w)$ evaluated at $w=0.25$ and $t \in \{T/6, 5T/6\}$. }\label{f1}
\end{figure}

\begin{figure}
\centering
\includegraphics[width=\linewidth]{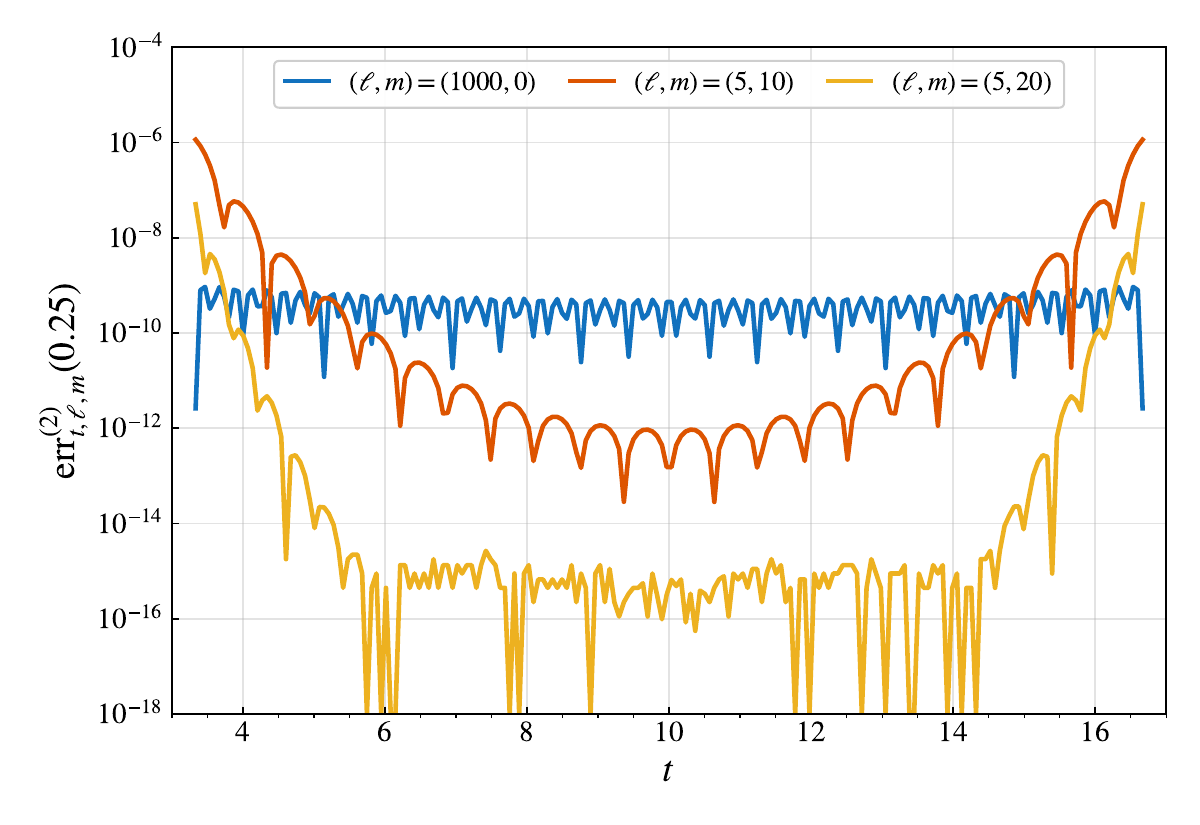}
\caption{Absolute error function for $f_{s}(t, w)$ evaluated at $w=0.25$ and $t \in \{T/6, 5T/6\}$. }\label{f2}
\end{figure}

 We have performed numerical experiments to test the effectiveness of the proposed acceleration technique. Since the problem reduces to the approximation of functions, we set, for clarity, $N=1$, $\sqrt{\mathcal L}=w \in \mathbb R$, $\mathbf{g_1}=1$ and $\mathbf{g_2}=1$. Straightforward calculations show that 
 \begin{equation}\label{err1}
 1 +2 \sum_{k=1}^{\infty}\Sigma_k w \cos(2 \pi k \displaystyle\frac{t}{T})= f_c(t,w)=\frac{T w \cos(w (t-T/2))}{2 \sin(T w/2)}
 \end{equation}
 and 
 \begin{equation}\label{err2}
 (t-\displaystyle\frac{T}{2})w +2\sum_{k=1}^{\infty}\Upsilon_k w\mathbf {g_2}\sin(2 \pi k \frac{t}{T})= f_s(t,w)=\frac{T w \sin(w (t-T/2))}{2 \sin(T w/2)}. 
 \end{equation}
 Figures \ref{f1} and \ref{f2} illustrate the convergence of the proposed approximations by showing the absolute error functions
\[
err^{(1)}_{t,\ell, m}(w)=|1 +2 \sum_{k=1}^{\ell}\Sigma_k w \cos(2 \pi k \displaystyle\frac{t}{T})  + 
 2 \Gamma_{t, \ell, m}(w)-  f_{c}(t, w)|
\]
and 
\[
err^{(2)}_{t,\ell, m}(w)=|(t-T/2)w +2 \sum_{k=1}^{\ell}\Upsilon_k w \sin(2 \pi k \displaystyle\frac{t}{T})  + 
 2 \Delta_{t, \ell, m}(w)-  f_{s}(t, w)|
\]
for $w=0.25$, $T=20$, and $t \in \{T/6, 5T/6\}$, and for different values of $\ell$ and $m$. The values of $t$ are chosen so that $|\mathcal I_t|\geq 1$.
In the considered region, away from the endpoints, the acceleration is very effective and  dramatically reduces the number of shifted linear systems to be solved.

\section{A  Fast Numerical Solver}\label{numerics}
 Based on the results of the previous section, we develop a numerical algorithm for approximating the solution of problem \eqref{wavenl}. Some numerical results are presented to illustrate its performance on sample problems. We also present experiments showing its application to a model of disinformation diffusion on networks. A reliable computation of the approximation \eqref{appf} requires specifying some choices. Specifically:
 \begin{itemize}
 
 \item\textbf{Selection of $\ell$ and $m$:}  The proposed acceleration scheme requires the regularity of the functions $f_i(k)$, $i=1,2$, in order to prove \eqref{taylor}. To guarantee this property, we choose $\ell$ such that it satisfies 
\[
\ell=\max\left\{\left\lceil \displaystyle\frac{T  \sqrt{\lambda_{max}}}{ 2 \pi} \right \rceil +3, 10\right\}
\]
where $\lambda_{max}$ is the largest eigenvalue of $\mathcal L$. When acceleration is applied, the estimates \eqref{gammaak1stima} show that $m=8$ steps are sufficient to ensure bounds 
of order ${\mathcal{O}}\left(\ell^{-2m}\right)={\mathcal{O}}\left(10^{-16}\right)$.
\medskip
 \item\textbf{Computation of $\sqrt{\mathcal L}\mathbf g$:} The matrix-vector product $\sqrt{\mathcal L}\mathbf g$ is computed via the Hale--Higham--Trefethen quadrature \cite{HHT}
 \[
 \sqrt{\mathcal L}\mathbf g \simeq \sum_{s=1}^\kappa \omega_k (z_k ^2I -\mathcal L)^{-1} \mathbf g.
 \]
 The method is based on the discretization of Cauchy’s contour integral, combined with optimal conformal mappings. This approach reduces the computation of the product of the matrix square root with a vector to the solution of a small set of independent linear systems.  In our implementation we set $\kappa=30$. 
 Since $\mathcal L $ is  positive semidefinite and  the nodes $z_k$ are imaginary, these systems have positive definite symmetric matrices, which are solved efficiently by using the PCG algorithm. 
 
\medskip
\item \textbf{Solution of shifted linear systems:}  Solving the sequence of shifted linear systems 
\[
\left (\mathcal L+ \mu_k^2 I \right)\mathbf x_k=\mathbf g, \quad \mu_k=\frac{2 \pi \upi k}{T}, \quad k=1,2, \ldots, M
\]
is at the heart of the proposed method.  The acceleration-based method requires $M={\mathcal{O}}\left(\ell +m\right)$, which is generally quite small. The acceleration-free method (with $m=0$) may require solving a large number $M$ of shifted linear systems. Our implementation uses the rational Krylov toolbox  (\textbf{RKToolbox})  for MATLAB \cite{BG}.  This framework makes it possible to solve all shifted linear systems  by using a single shared basis computed by the function \textbf{rat\_krylov} applied to $\mathcal L$ with poles $\left[-\mu_1, \ldots, -\mu_{\ell+m}, \inf\right]$. Once the basis is available, each $\mathbf x_k$ can be approximated at a cost linear in the size of $\mathcal L$. 
 \end{itemize}

\begin{figure}[htbp]
    \centering
    
    \begin{subfigure}[b]{0.8\textwidth}
        \centering
        \includegraphics[width=\textwidth]{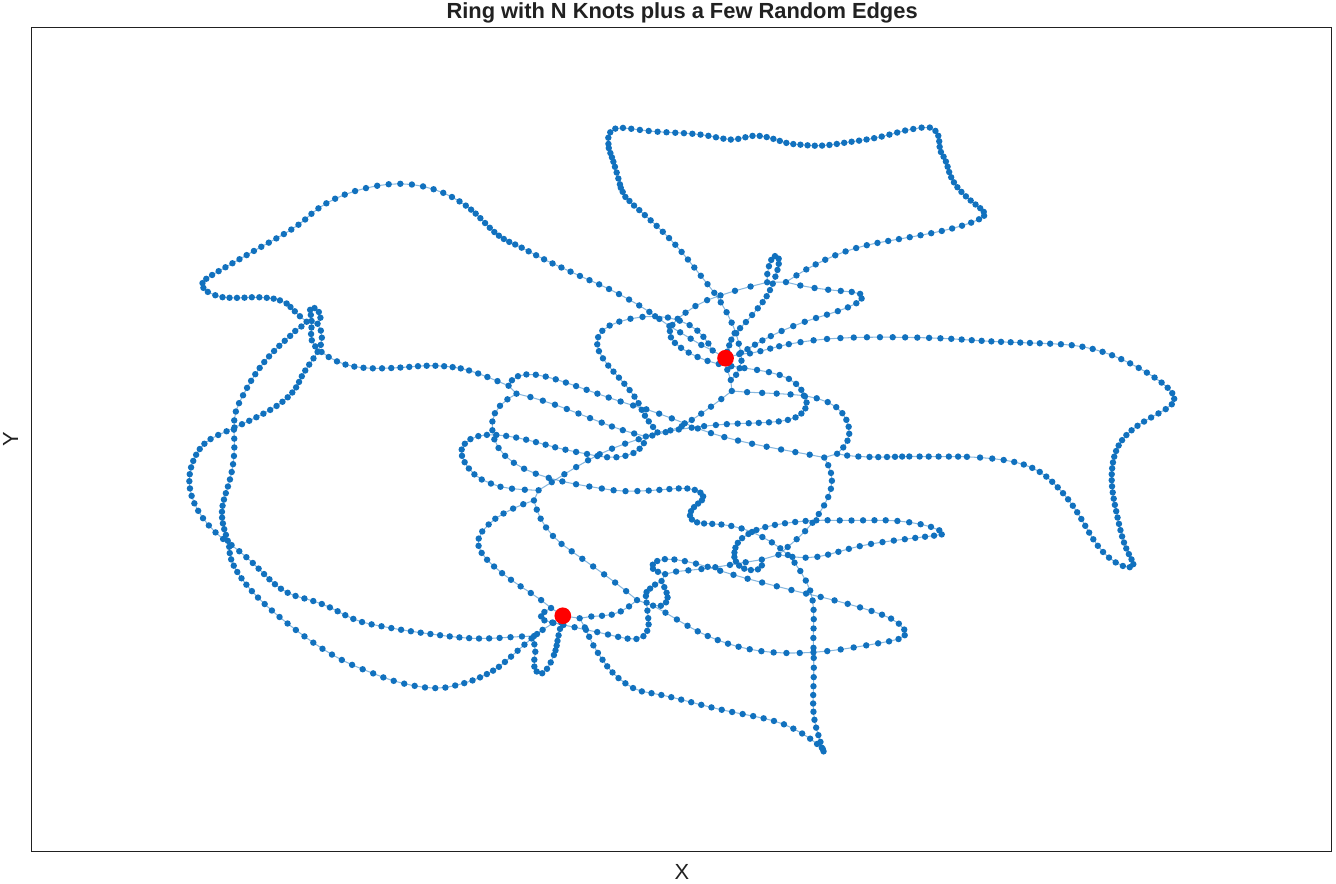}
    \end{subfigure}
    
    \vspace{0.5cm} 
    
    \begin{subfigure}[b]{0.8\textwidth}
        \centering
        \includegraphics[width=\textwidth]{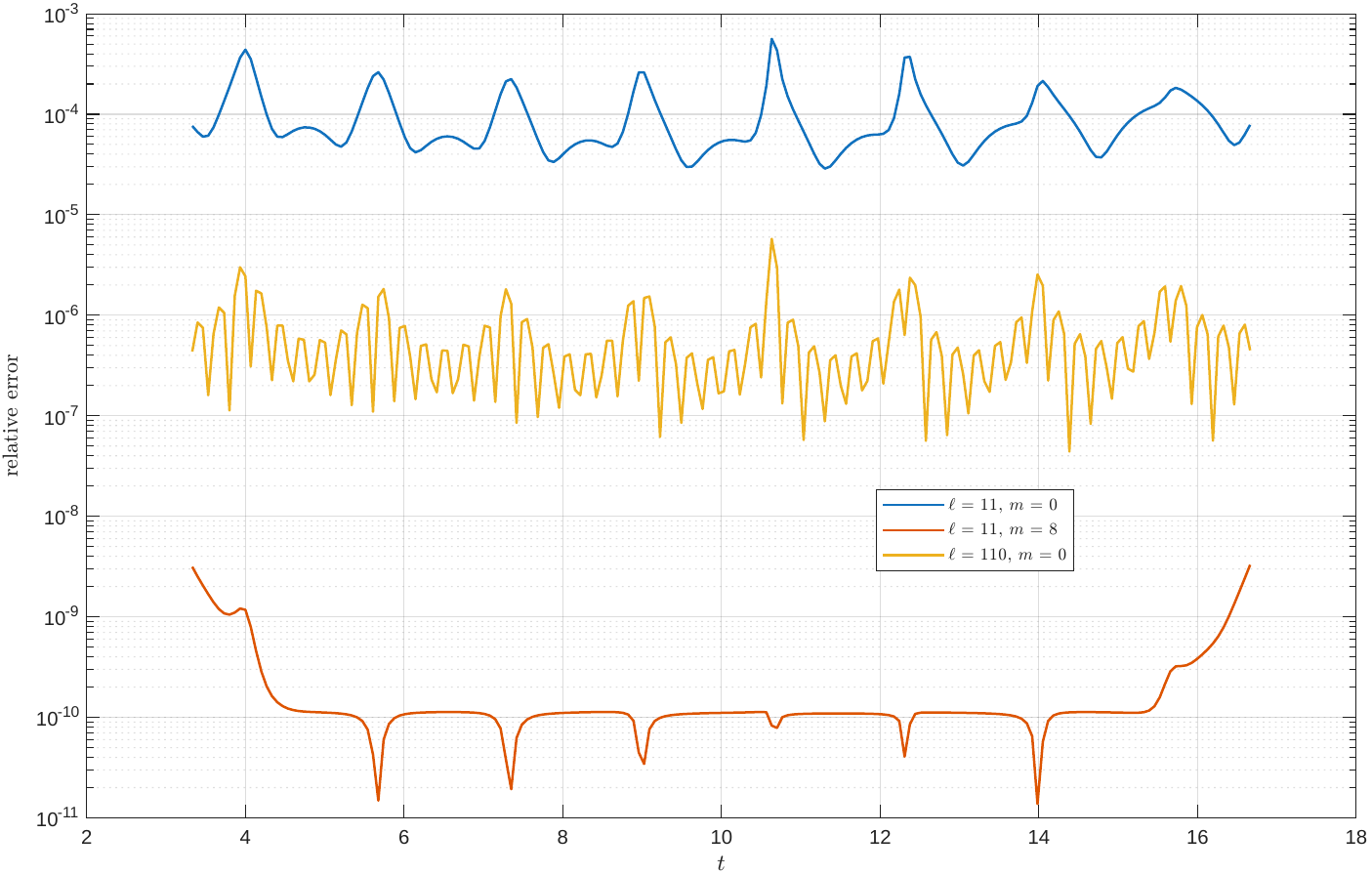}
    \end{subfigure}
    
    \caption{Structure of the network  with $N=1024$ nodes and relative errors generated for different values of $\ell$ and $m$ with initial conditions $\textbf{rng}(1);\mathbf g1=\textbf{rand}(N,1); \mathbf g2=\textbf{rand}(N,1)$. }\label{fring}
\end{figure}

\begin{figure}[htbp]
    \centering
    
    \begin{subfigure}[b]{0.8\textwidth}
        \centering
        \includegraphics[width=\textwidth]{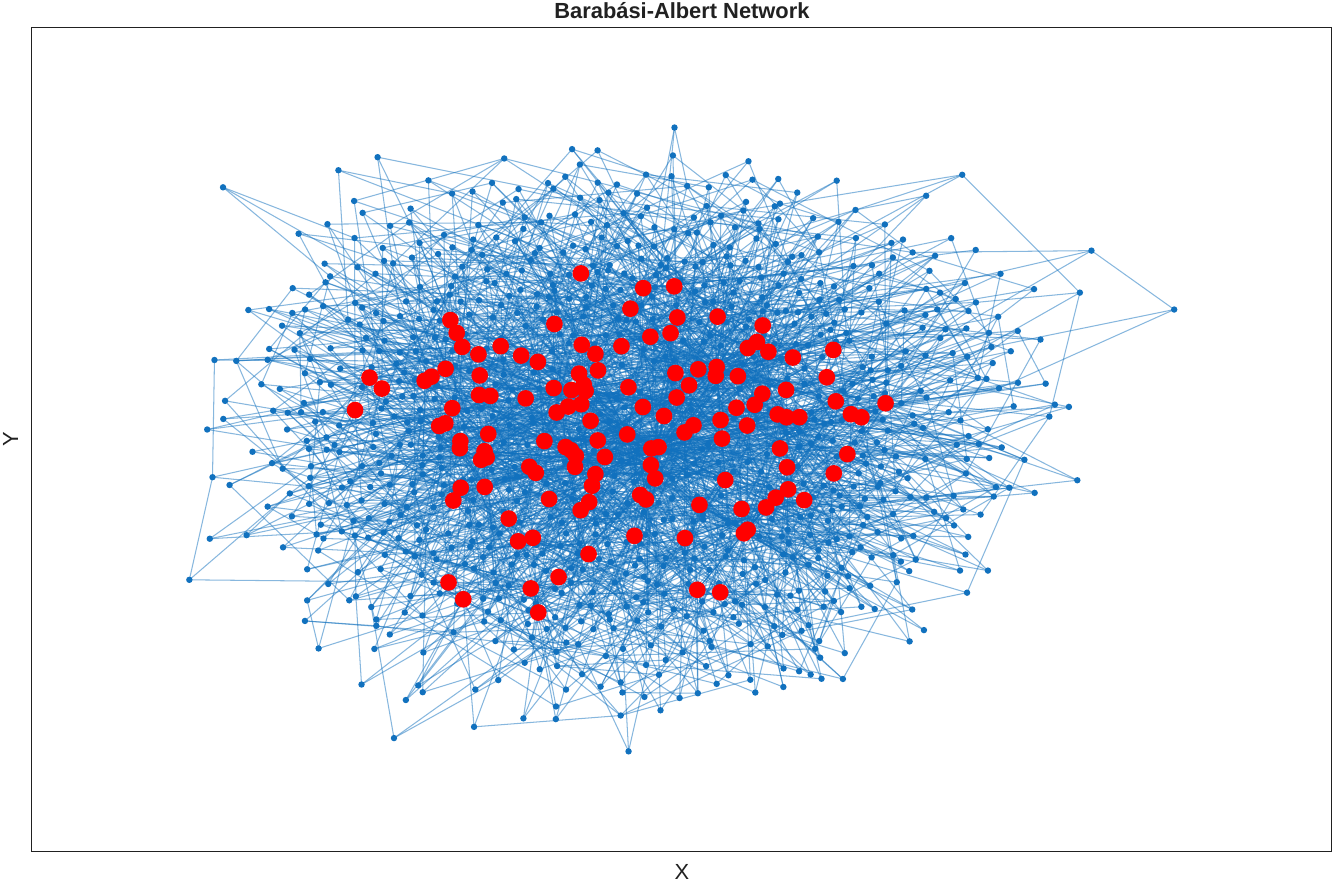}
    \end{subfigure}
    
    \vspace{0.5cm} 
    
    \begin{subfigure}[b]{0.8\textwidth}
        \centering
        \includegraphics[width=\textwidth]{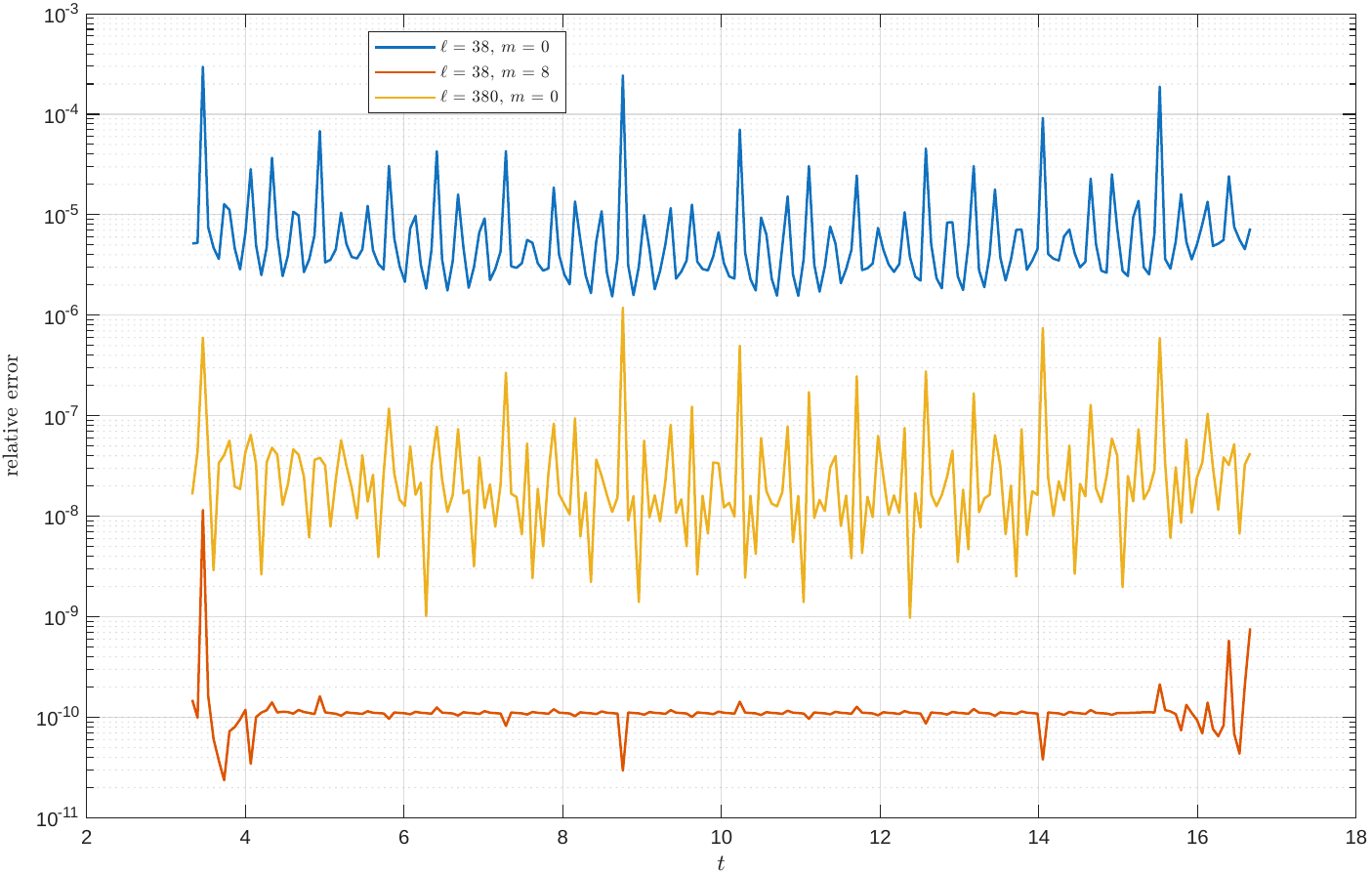}
    \end{subfigure}
    
    \caption{Structure of the network  with $N=1024$ nodes and relative errors generated for different values of $\ell$ and $m$ with initial conditions $\textbf{rng}(1);\mathbf g1=\textbf{rand}(N,1); \mathbf g2=\textbf{rand}(N,1)$. }\label{fba}
\end{figure}

 The resulting algorithm has been implemented in MATLAB R2026b and tested on several synthetic networks.   The reference solutions are computed using the spectral decomposition of $\mathcal L$ obtained with \textbf{eig} and the backslash operator for solving linear systems. The first test considers a ring with $N=1024$ nodes plus a few random edges. Figure \ref{fring} shows the structure of the network and the computed relative errors  $\parallel \mathbf u_{\ell,m}(t) -\mathbf u(t) \parallel_2/ \parallel \mathbf u_{\ell,m}(t)\parallel_2$.
Figure \ref{fba} shows the results of the same test on a Barab\'asi–Albert model. 
The plots of the networks  are produced in MATLAB using the 'force' layout. By default, this layout automatically places highly connected nodes (hubs), marked in red, near the center.
In both tests, the relative error  in the computation of $\sqrt{\mathcal L}\mathbf g$ is of order $\num{1.0e-10}$, whereas the maximum relative error in the solution of the shifted linear systems is of order  $\num{1.0e-11}$.  We see that the acceleration scheme dramatically reduces the number of systems to be solved while at the same time achieving higher accuracy.
 
 Subsequently, we tested our algorithm on a simplified model of 
 disinformation spread across a network. In this model  $\mathcal L$ is the Laplacian of the undirected graph, $(\mathbf u(t))_i$ is the intensity of disinformation at node $i$ at time $t$, $\mathbf u^+(t)$ is the advancing front and $\mathbf u^-(t)$ the wave reflected by resistant communities and fact-checkers. The initial conditions are  the average value of $\mathbf u(t)$ on $[0, T]$, i.e., $\mathbf{g_1}=\displaystyle\frac{1}{T}\displaystyle \int_0^T \mathbf{u}(t) \,\mathrm{d} t$,  and $\mathbf h= \sqrt{\mathcal L} \mathbf{g_2}=\displaystyle\frac{\mathbf u(T)-\mathbf u(0)}{T}$. It is worth noting that if $\mathbf e^T \mathbf h=0$, $\mathbf e^T=\left[ \, \ldots, 1\right]$, then $\sum_i(\mathbf u(T))_i = \sum_i(\mathbf u(0))_i$ and, hence, the total amount of disinformation is constant at the endpoints. In other words, in this situation there is no loss or creation of disinformation, only redistribution. It is also interesting to note that \eqref{err1} and \eqref{err2} imply that the solutions $\mathbf u^+(t)$ and $\mathbf u^-(t)$ can be described by the action of the matrix functions $f_c(t)= \cos( \sqrt{\mathcal L}(t-T/2))$  and 
 $f_s(t)= \sqrt{\mathcal L}\sin( \sqrt{\mathcal L}(t-T/2))$  on suitable vectors.  Taking into account the corresponding Taylor series expansions, we see that these functions depend on $\mathcal L$ rather than on $\sqrt{\mathcal L}$, and that contributions from distant nodes are negligible.   In other words, the principle of locality and the propagation of the wave at a finite speed are essentially preserved.

 To illustrate the behavior of our model, we generated a synthetic network with three communities, including hubs that inject disinformation into the network and fact-checkers that hinder its dissemination.  Algorithm \ref{alg1} describes the MATLAB code used for the network generation. 

   \colorbox[rgb]{0.74,0.83,1}{
        \begin{minipage}{0.65\textwidth}
            \SetAlgoLined
            \SetNlSty{textbf}{}{:}
            \begin{algorithm}[H]
            \DontPrintSemicolon
            clear; close all; rng(7);\\
                  N = 1026; nc = 3; sz = N/nc;\\
comm = repelem(1:nc, sz)';\\
P    = 0.01*cr + 0.14*(comm == comm');   \\           
A    = triu(rand(N) < P, 1);  A = double(A + A'); \\
for c = 1:nc-1      \\                             
    A(c*sz-sz+1, c*sz+2) = 1;  A(c*sz+2, c*sz-sz+1) = 1; \\
end \\
hubs = [1 2 3];  \\                                
for h = hubs\\
    idx = randperm(N, p);  idx(idx == h) = []; \\
    A(h, idx) = 1;  A(idx, h) = 1; \\
end \\
fcheck = 2*sz + (5:9);    \\                       
 for h = fcheck \\
     idx = randperm(N, q);  idx(idx == h) = []; \\
     A(h, idx) = 1;  A(idx, h) = 1; \\
 end
                  \caption{Network Generation} \label{alg1}
                  \end{algorithm}
      \end{minipage}}

Algorithm \ref{alg2} describes the MATLAB code used for the initial data generation and 
the definition of the time horizon. We smooth the initial data and restrict the time horizon in order to avoid values of $|\sin(T w/2)|$ evaluated on the nonzero spectrum of $\sqrt{\mathcal L}$  that are too small.

\colorbox[rgb]{0.74,0.83,1}{
        \begin{minipage}{0.85\textwidth}
            \SetAlgoLined
            \SetNlSty{textbf}{}{:}
            \begin{algorithm}[H]
            \DontPrintSemicolon
            [V, D] = eig(full(L));  lam = max(diag(D), 0);  w = sqrt(lam);\\
            raw = zeros(N,1);  raw(comm == 1) = 1;  raw(hubs) = 2;  raw(fcheck) = -0.5;\\
            g1  = (speye(N) + L)\textbackslash raw; \\
            g2  = double(comm == 1);  g2 = g2 - mean(g2);\\
            g2  = (speye(N) + L)\textbackslash g2;\\
            wp = w(w > 1e-6); Ts = linspace(8, 12, 2001); \\
            sc = arrayfun(@(Tv) min(abs(sin(Tv*wp/2))), Ts);\\
            $[\rm{scm}, \rm{ib}]$ = max(sc);  T = Ts(ib);
 \caption{Initial Data Generation and Time Horizon Setting with Smoothing} \label{alg2}
                  \end{algorithm}
      \end{minipage}}

 \bigskip
 
\begin{figure}[htbp]
    \centering
    
    \begin{subfigure}[b]{0.8\textwidth}
        \centering
        \includegraphics[width=\textwidth]{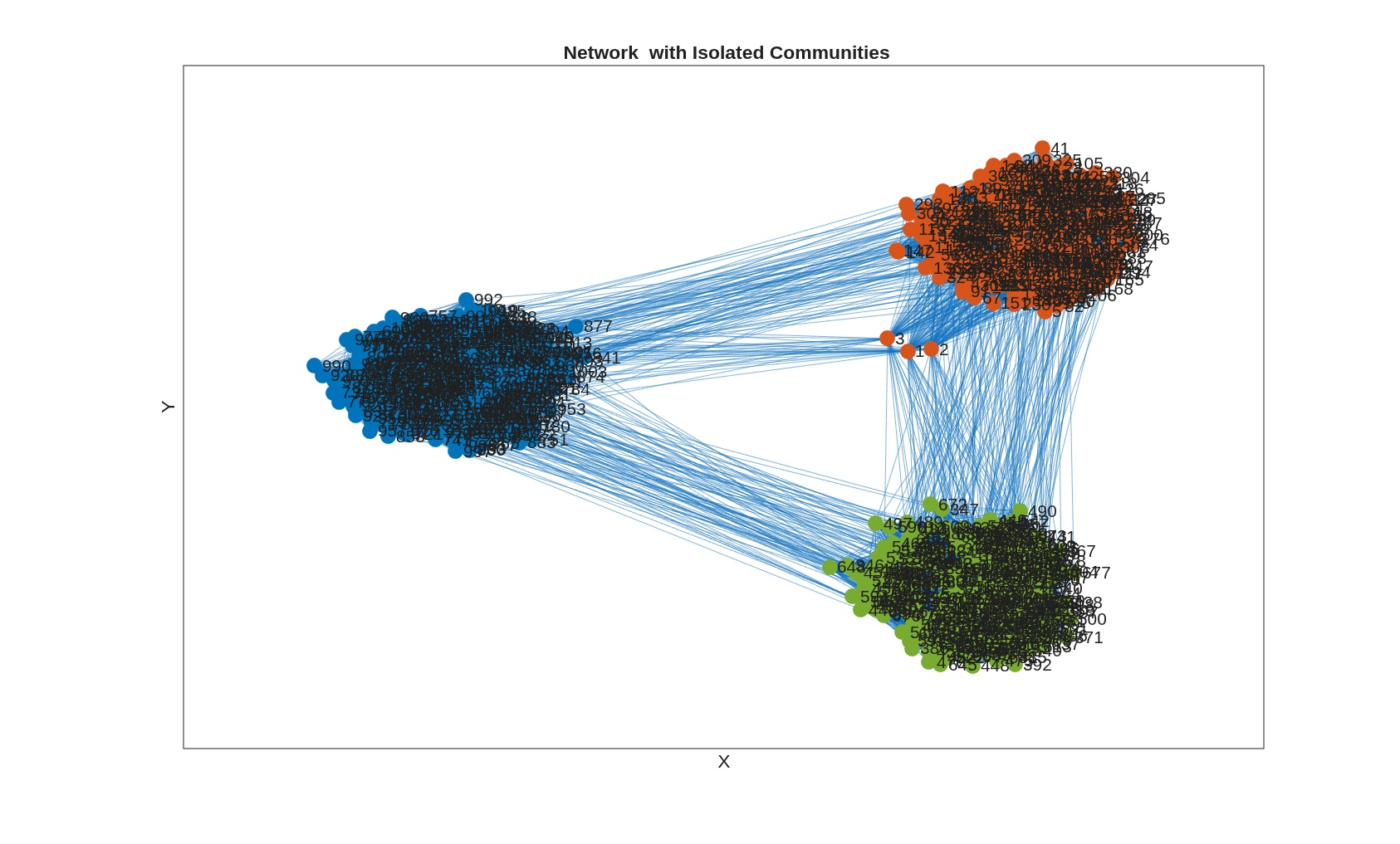}
    \end{subfigure}
    
    \vspace{0.5cm} 
    
    \begin{subfigure}[b]{0.8\textwidth}
        \centering
        \includegraphics[width=\textwidth]{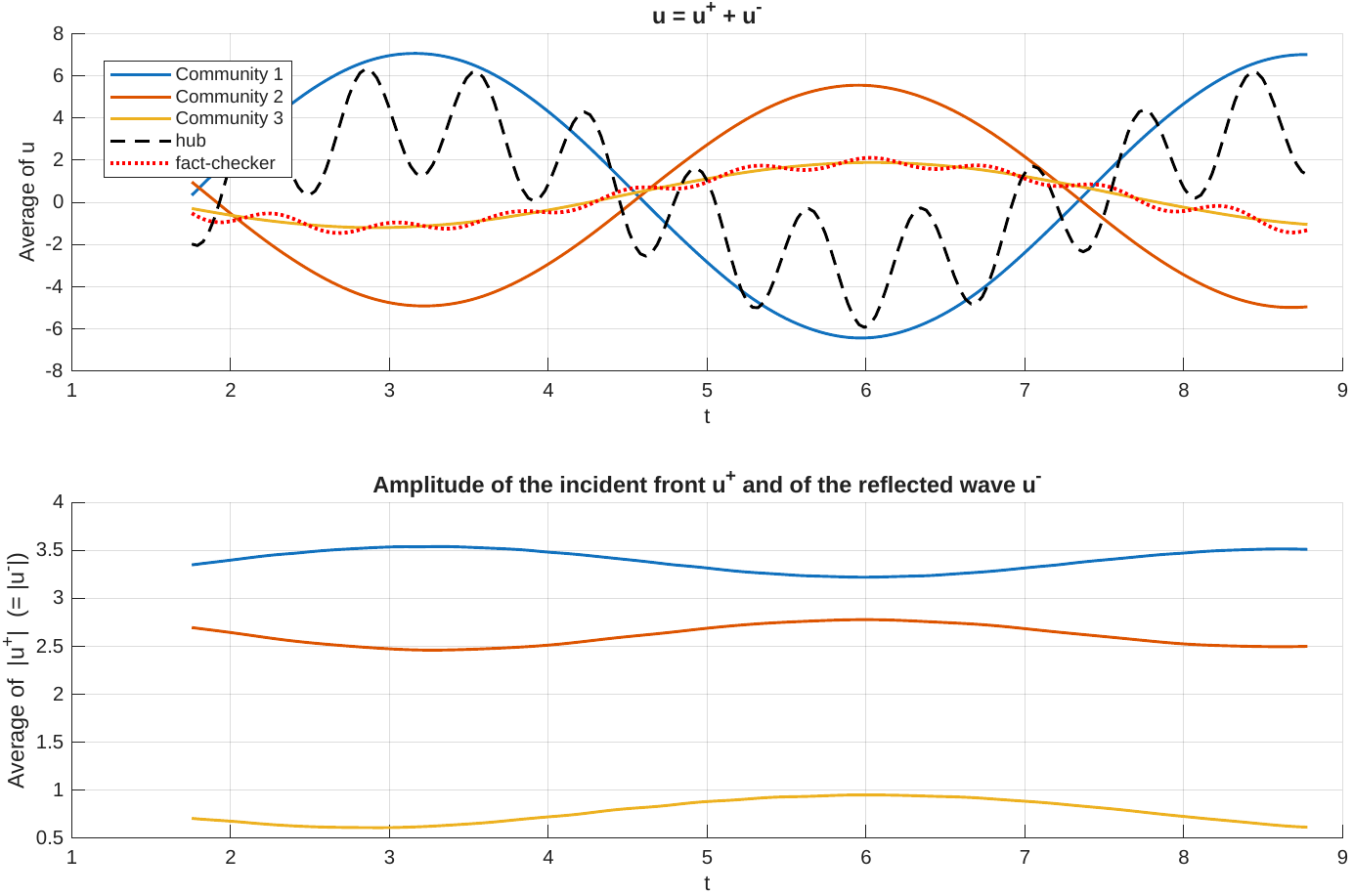}
    \end{subfigure}
    
    \caption{Averages per communities with $cr=0.1$ and $(p,q)=(3, 0)$.}\label{fwave1}
\end{figure}

\begin{figure}[htbp]
    \centering
    
    \begin{subfigure}[b]{0.8\textwidth}
        \centering
        \includegraphics[width=\textwidth]{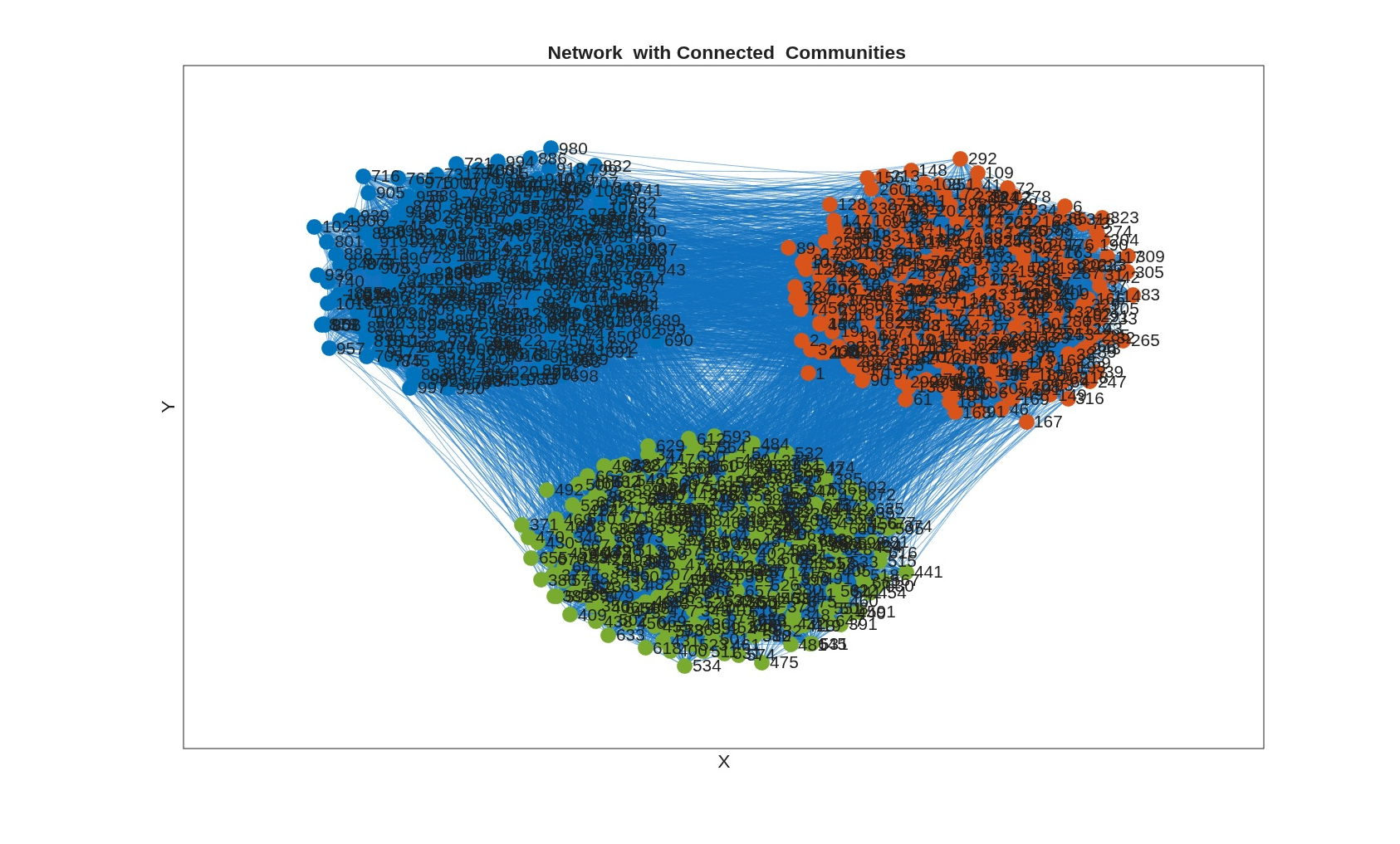}
    \end{subfigure}
    
    \vspace{0.5cm} 
    
    \begin{subfigure}[b]{0.8\textwidth}
        \centering
        \includegraphics[width=\textwidth]{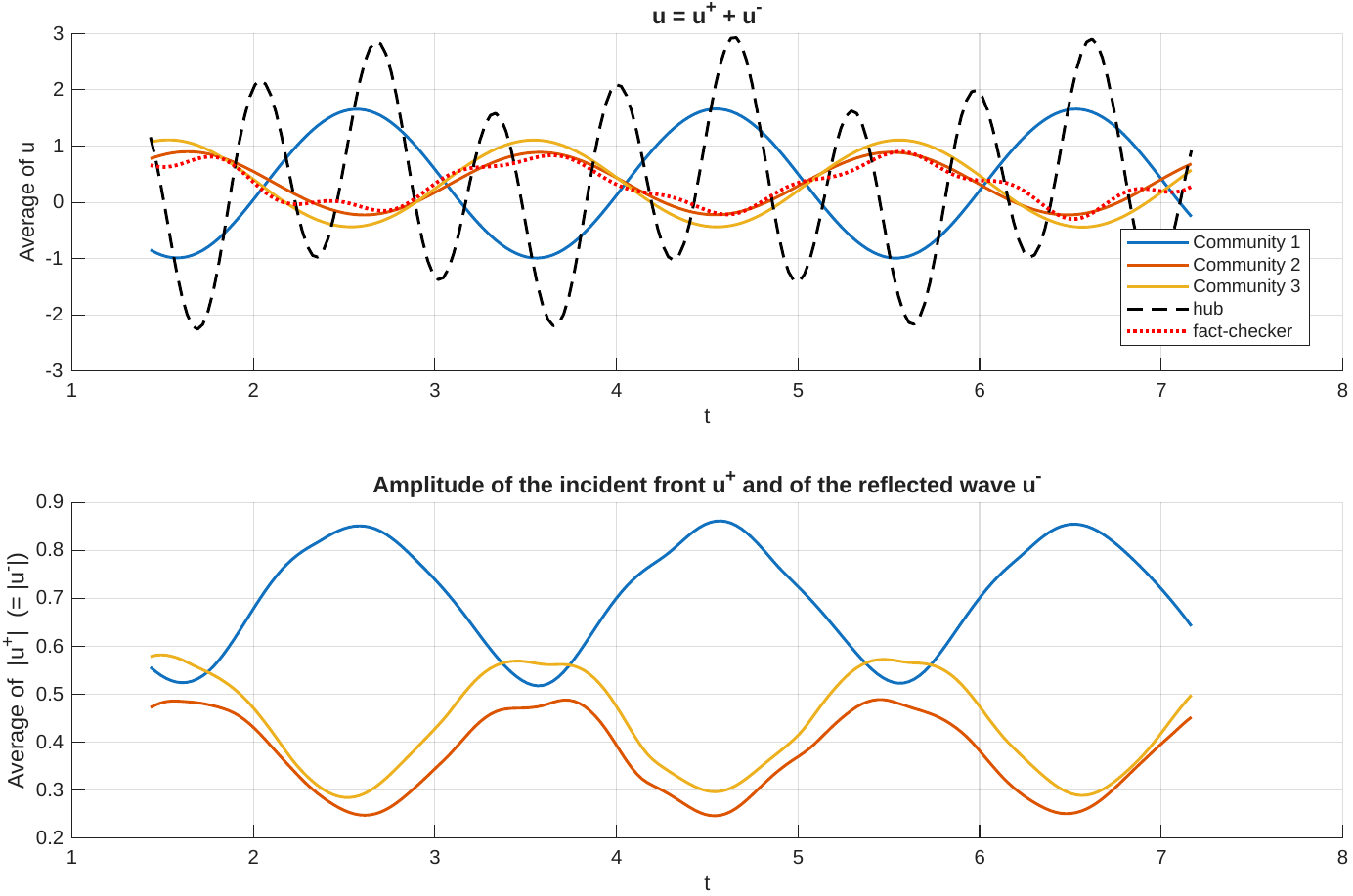}
    \end{subfigure}
    
    \caption{Averages per communities with $cr=1$ and $(p,q)=(35, 35)$.}\label{fwave2}
\end{figure}

 Figures \ref{fwave1} and \ref{fwave2} show the results for a network with fairly isolated communities ($cr=0.1$) and $(p,q)=(3, 0)$, and for a network with fairly well-connected communities ($cr=1$) and $(p,q)=(35, 35)$, respectively.

Observe that $\mathbf u(t)$ oscillates and can become negative: it is not a prevalence or a probability, but rather a deviation from a baseline, or an amplitude. The results show that mechanisms for protection against exposure to disinformation can stem from the isolation of communities with a prevalence of antibodies or from the ability to propagate antibodies throughout the network.

\section{Numerical Computation of the Matrix Kernel}\label{kernelsect}
Computing the kernel of the Laplacian matrix $\mathcal L$ is an important step in characterizing the topological properties of the associated graph.
This section stems from the observation that the theoretical results described in Section \ref{theory} can be applied to the problem of numerically determining a basis for the kernel of $\sqrt{\mathcal L}$ and, a fortiori, of $\mathcal L$.  Since these matrices are symmetric, we begin by studying the decay of the function $f_t(x)$  in  \eqref{solution} for real arguments. 

We have the following result. 
 \begin{theorem}\label{firstest}
 Let $x\in \mathbb R$ with $|x|\geq 1/T$.  Then the following bound holds 
 \[
 |f_{T/2}(x)|\leq \displaystyle\frac{4}{\upe-1} \upe^{-T |x|/4}.
 \]
 \end{theorem}
\begin{proof} For 
\[
s:=\frac{T|x|}{2}\ \ge\ \frac12 ,
\]
we obtain
\[
|f_{T/2}(x)|=\frac{2s}{\upe^{s}-\upe^{-s}}
=\frac{2s\,\upe^{-s}}{1-\upe^{-2s}} .
\]
Since $s\ge 1/2$, we have $\upe^{-2s}\le \upe^{-1}$, hence $1-\upe^{-2s}\ge 1-\upe^{-1}>0$.  The numerator can be rewritten as  
$2s\,\upe^{-s}=2\,\bigl(s\,\upe^{-s/2}\bigr)\,\upe^{-s/2}$. The function $h(s)=s\,\upe^{-s/2}$ on $[0,\infty)$ has derivative $h'(s)=\upe^{-s/2}(1-s/2)$, so it attains its maximum at $s=2$, where $h(2)=2\upe^{-1}$.  
Therefore 
\[
|f_{T/2}(x)|\le \frac{4}{\upe\,(1-\upe^{-1})}\,\upe^{-s/2}
=\frac{4}{\upe-1}\,\upe^{-s/2}.
\]
Since $s/2=T|x|/4$, this yields
\[
|f_{T/2}(x)|\le \frac{4}{\upe-1}\,\upe^{-T|x|/4}.
\smartqed
\]
\end{proof}

As a consequence, we have the following result. \begin{theorem}\label{secondtest}
Let $0=\lambda_1=\ldots=\lambda_{\ell-1}<\lambda_{\ell}\leq \ldots \lambda_N$ be the eigenvalues  of $\sqrt{\mathcal L}$  with corresponding orthogonal eigenvectors $\B v_1, \ldots \B v_N$.  Let $\mathbf{x}(t)$ be defined as $\mathbf{x}(t)=f_t(\sqrt{\mathcal L})\mathbf{g}$  with $\mathbf{g}\in \mathbb R^N$. Then, 
 for $T\geq \displaystyle\frac{M}{\lambda_\ell}$ the following bound holds 
 \[
 \parallel \mathbf{x}(t) - \sum_{i=1}^{\ell-1} \B v_i(\B v_i^T\mathbf{g})\parallel _2  \leq \displaystyle\frac{4}{\upe-1} \upe^{-M/4}\parallel \mathbf{g} \parallel _2 , \quad 0\leq t\leq \displaystyle\frac{T}{2}.
 \]
 \end{theorem}
\begin{proof}
From  \eqref{solution} one deduces that 
\[
 \mathbf{x}(t) =\sum_{i=1}^N f_t(\lambda_i) \B v_i \B v_i^T \mathbf{g}
\]
which gives 
\[
 \mathbf{x}(t)- \sum_{i=1}^{\ell-1} \B v_i \B v_i^T \mathbf{g}=\sum_{i=\ell}^N f_t(\lambda_i) \B v_i \B v_i^T \mathbf{g} =Q_\ell D_\ell Q_\ell^T \mathbf{g}
\]
with 
\[
Q_\ell =\left[ \B v_\ell,  \B v_{\ell+1}, \ldots, \B v_{N} \right], \quad D_\ell=\diag\left[f_t(\lambda_\ell), f_t(\lambda_{\ell+1}), \ldots, f_t(\lambda_N)\right].
\]
Since $f_t(x)$ is an increasing function of $t$, Theorem \ref{firstest} implies that 
\[
 \parallel \mathbf{x}(t) - \sum_{i=1}^{\ell-1} \B v_i(\B v_i^T\mathbf{g})\parallel _2 \leq  \parallel Q_\ell \parallel _2\parallel D_\ell \parallel _2\parallel Q_\ell^T \parallel _2\parallel \mathbf{g} \parallel _2 \leq \displaystyle\frac{4}{\upe-1} \upe^{-M/4}\parallel \mathbf{g} \parallel _2.
\]
\end{proof}

To evaluate  $\mathbf{x}(t)$  at $t=T/2$, we can rely on an appropriate modification of Theorem \ref{main}.

\begin{theorem}\label{kernel}
For the solution of the problem \eqref{abstractproblemnewnew} with $\sigma=1$ we have 
\[
\mathbf x(\displaystyle\frac{T}{2}, \mathbf g)=\mathbf g+2\sum_{k=1}^{\infty}\left(\mathcal L+ \displaystyle\frac{4 \pi^2  k^2  I}{T^2} \right)^{-1}
\mathcal L \mathbf g\cos(\pi k).
\]
\end{theorem}

The application of the proposed acceleration scheme leads to an approximation  $\mathbf x_{\ell, m}(\displaystyle\frac{T}{2}, \mathbf g)$ of $\mathbf x(\displaystyle\frac{T}{2}, \mathbf g)$ of the form 
\[
\mathbf x_{\ell, m}(\displaystyle\frac{T}{2}, \mathbf g) =\mathbf{g} + 2\sum_{k=1}^{\ell}\left(\mathcal L+ \displaystyle\frac{4 \pi^2  k^2  I}{T^2} \right)^{-1}
\mathcal L \mathbf g\cos(\pi k) +  2 {\B \Gamma}_{T/2, \ell, m}, 
\]
where     
\[
{\B \Gamma}_{T/2, \ell, m}= \sum_{j=\ell+1}^{\ell+m}\frac{{\B \gamma}_{j}^{(j-\ell-1)}\left[ 2 \cos( \pi j ) - \cos(\pi (j-1))\right] -{\B \gamma}_{j+1}^{(j-\ell-1)} \cos( \pi j)}{4^{j-\ell}}, 
\]
and 
\[
{\B\gamma}_k^{(0)}= \left(\mathcal L+ \displaystyle\frac{4 \pi^2  k^2  I}{T^2} \right)^{-1}
\mathcal L \mathbf g, \quad k\geq 1, 
\]
and 
\[
{\B \gamma}_{k}^{(j)}=-{\B \gamma}_{k-1}^{(j-1)}+ 2 {\B \gamma}_{k}^{(j-1)} - {\B \gamma}_{k+1}^{(j-1)}, \quad j \ge 1.
\]
Now suppose that $\kappa$ is an upper bound on the dimension of the kernel of $\mathcal L$, i.e.,  $\kappa \geq \ell$, and $T$ is sufficiently large, say $T\geq \displaystyle\frac{200}{\lambda_\ell}$. For randomly generated vectors $\mathbf g^{(j)}$, $1\leq j\leq \kappa$,  first compute $\mathbf z_j=\mathbf x_{\ell, m}(\displaystyle\frac{T}{2}, \mathbf g^{(j)})$ and then form the matrix $B$ whose columns are the vectors $\mathbf w_j$, $1\leq j\leq \kappa$,  which form an orthonormal basis of the vector space spanned by $\mathbf z_j$, $1\leq j\leq \kappa$.  Let $G=B^T \mathcal L B$ be the projected matrix and $G=V D V^T$ its spectral decomposition, with the diagonal entries of $D$ in ascending order. Set a cut-off threshold $tol>0$ and let $s$ be the number of eigenvalues of $G$ less than or equal to $tol$. Then the first $s$ columns of the matrix $\widehat B=BV$ give a computed approximation of a basis of the null space of the Laplacian matrix $\mathcal L$. 

\begin{figure}[h]
    \centering
    \includegraphics[width=0.8\linewidth]{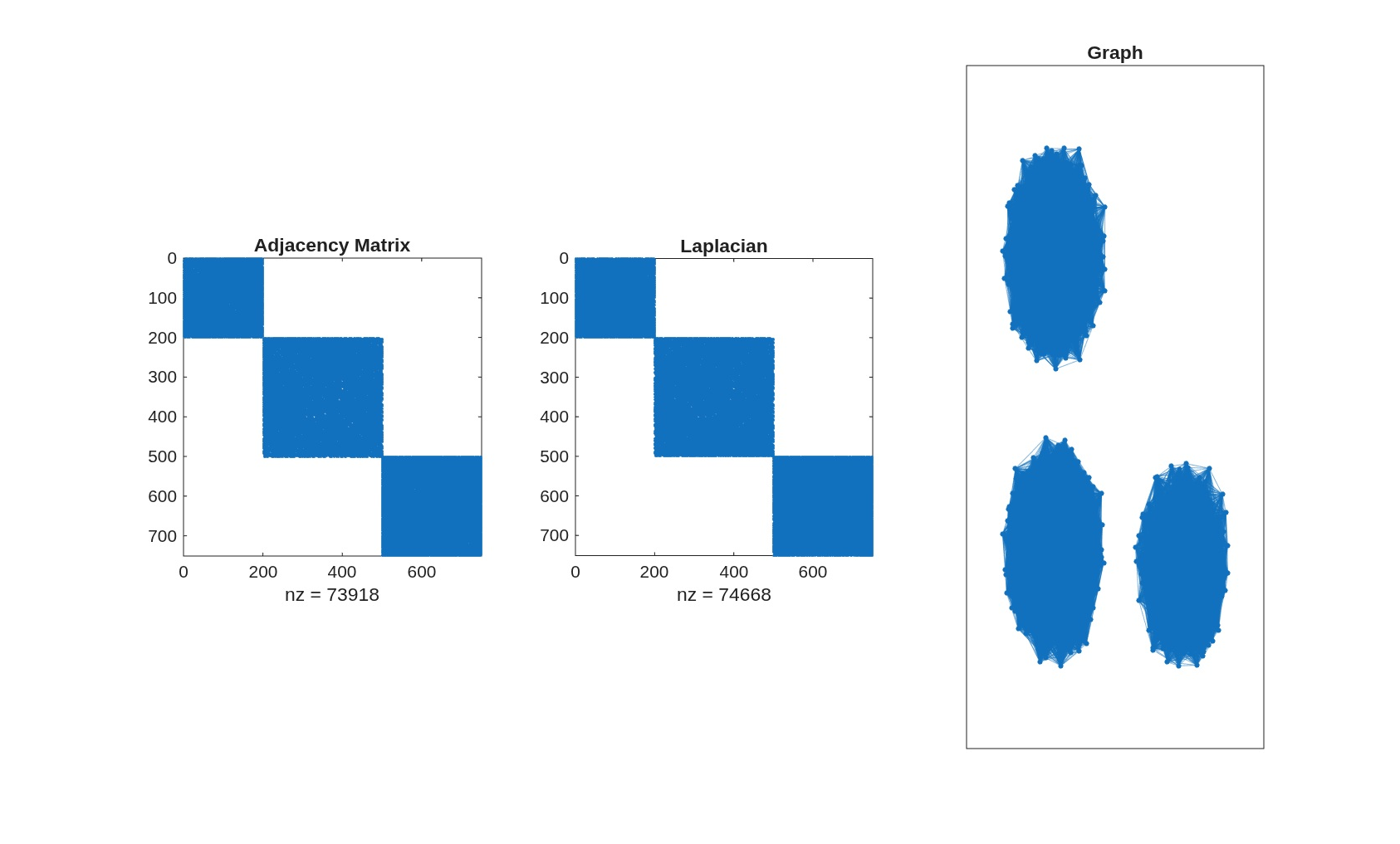}
    \caption{Random graph with $750$ nodes distributed across three communities of $200$, $300$, and $250$ nodes, respectively. Each block is an Erd\H{o}s–R\'enyi random graph.}
    \label{fkernel}
\end{figure}

To test this procedure numerically, we generated a random graph with three disjoint components, as shown in Figure \ref{fkernel}. 

Table \ref{tt1} reports the error $max_i \sqrt{1-\sigma_i^2}$, where $\sigma_i$ are the singular values of $(\widehat B(\colon, 1\colon s))^T H (\colon, 1\colon s)$,    where $H$ is the eigenvector matrix generated by $\textbf{eig}$ after the eigenvalues have been sorted in ascending order.  We set 
$tol=\num{1.0e-10}$, $\kappa=5$ and $T=100$.
\begin{table}[ht]
\centering
\caption{Error as a function of the pair $(l,m)$.} \label {tt1}
\label{tab:errors_lm}
\begin{tabular}{l *{3}{S[table-format=1.2e-2]}}
\toprule
& \multicolumn{3}{c}{$(l,m)$} \\
\cmidrule(lr){2-4}
 & {$(1,1)$} & {$(1,2)$} & {$(1,3)$} \\
\midrule
$\max_i \sqrt{1-\sigma_i^2}$ & 6.8e-04 & 5.5e-08 & 1.4e-08    \\
\bottomrule
\end{tabular}
\end{table}

\begin{figure}[h]
    \centering
    \includegraphics[width=0.8\linewidth]{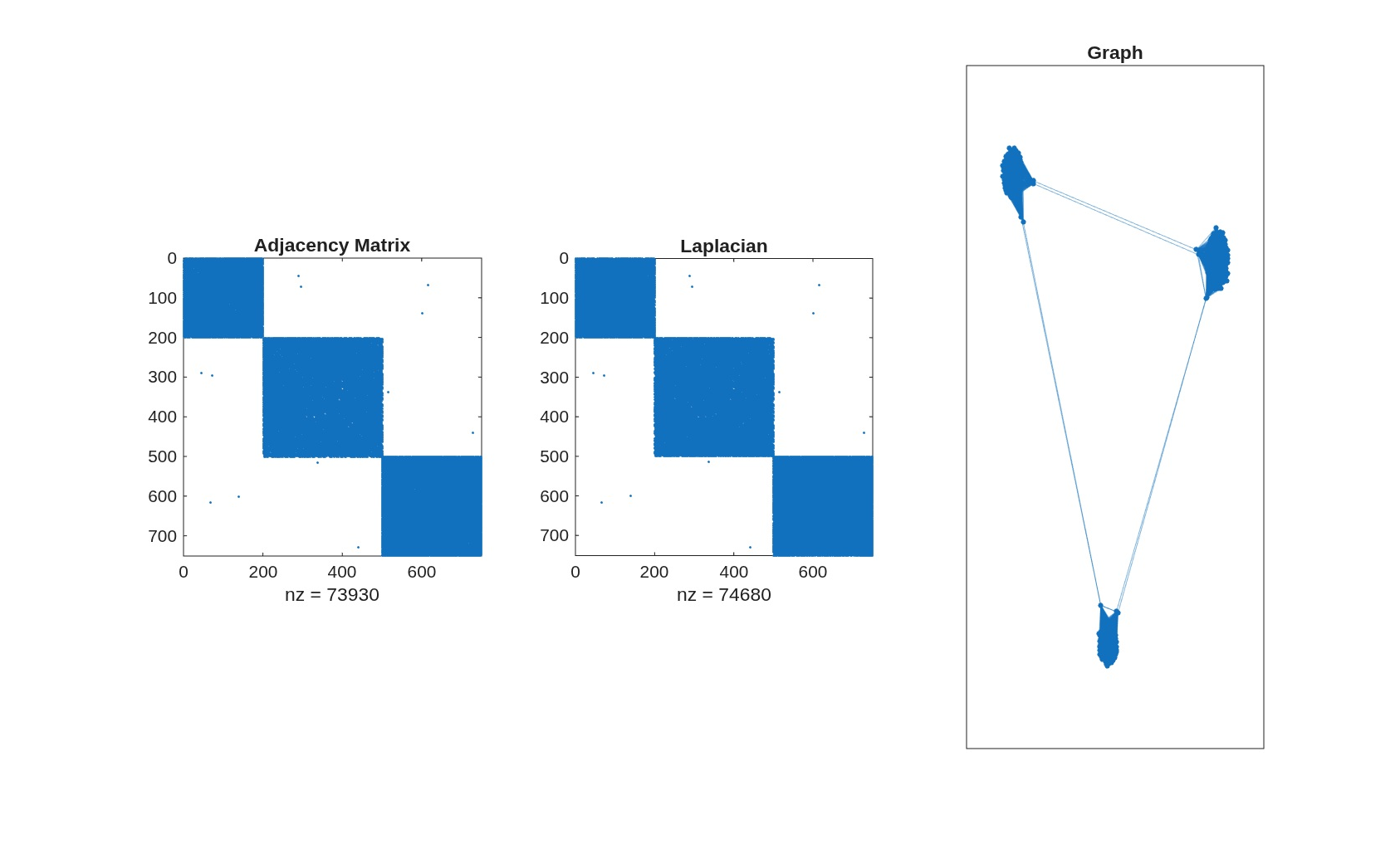}
    \caption{Weakly connected random graph with $750$ nodes distributed across three communities of $200$, $300$, and $250$ nodes, respectively. Each block is an Erd\H{o}s–R\'enyi random graph with two random edges between each pair of communities.}
    \label{fkernel2}
\end{figure}

Similar results are shown in Figure \ref{fkernel2} and Table \ref{tt2} for a random weakly connected graph. 

\begin{table}[ht]
\centering
\caption{Error as a function of the pair $(l,m)$.} \label {tt2}
\label{tab:errors_lm1}
\begin{tabular}{l *{3}{S[table-format=1.2e-2]}}
\toprule
& \multicolumn{3}{c}{$(l,m)$} \\
\cmidrule(lr){2-4}
 & {$(1,1)$} & {$(1,2)$} & {$(1,3)$} \\
\midrule
$\max_i \sqrt{1-\sigma_i^2}$ & 1.8e-05 & 3.0e-08 & 2.1e-08   \\
\bottomrule
\end{tabular}
\end{table}

In both cases, $7$ linear systems are sufficient to obtain an approximation of the subspace basis at the level of machine precision. Observe that these systems are positive definite and can therefore be solved efficiently using the PCG  method. Furthermore, the systems are independent, so they can be solved simultaneously.

\section{Conclusion and Future Work}\label{end}
In this work, we have initiated the study of the wave equation on a graph with non-local initial conditions. We provided an explicit representation of the solution in the form of a series expansion. Calculating the coefficients of this series requires solving a sequence of shifted systems involving the graph's Laplacian matrix. We have proposed a scheme to accelerate the convergence of the series, which allows for accurate approximations of the solution by solving only a few systems. We have also discussed the application of these results to the study of a model for the spread of disinformation on networks, as well as to the computation of a basis for the null space of the Laplacian matrix. In particular, for this  latter application, the method exhibits very rapid convergence, likely due to further properties related to rational Krylov methods that we are currently investigating.  Future work will focus on the analysis of more realistic models that incorporate a damping term in the wave equation.

\begin{acknowledgements}
The author is a member of INdAM/GNCS.
\end{acknowledgements}

\bibliographystyle{plain} 
\bibliography{biblio}

@Article{Aceto2025ER,
author={Aceto, L.
and Gemignani, L.},
title={Computing the action of the matrix generating function of {B}ernoulli polynomials on a vector with an application to non-local boundary value problems},
journal={Advances in Computational Mathematics},
year={2025},
month={Apr},
day={10},
volume={51},
number={2},
pages={19},
issn={1572-9044},
doi={10.1007/s10444-025-10231-1},
url={https://doi.org/10.1007/s10444-025-10231-1}
}

@article {Boito1,
AUTHOR = {Boito, P. and Eidelman, Y. and Gemignani, L.},
     TITLE = {Efficient solution of parameter-dependent quasiseparable
              systems and computation of meromorphic matrix functions},
    JOURNAL = {Numerical Linear Algebra with Applications},
    VOLUME = {25},
      YEAR = {2018},
    NUMBER = {6},
     PAGES = {e2141, 13},
      ISSN = {1070-5325},
   MRCLASS = {65F30 (15A18 15A24 65F60)},
  MRNUMBER = {3890974},
MRREVIEWER = {Chun-Hua Guo},
       DOI = {10.1002/nla.2141},
       URL = {https://doi.org/10.1002/nla.2141},
}

@Article{Boito2025,
author={Boito, P.
and Eidelman, Y.
and Gemignani, L.},
title={Numerical solution of nonclassical boundary value problems},
journal={Numerical Algorithms},
year={2025},
month={Oct},
day={01},
volume={100},
number={2},
pages={745-768},
issn={1572-9265},
doi={10.1007/s11075-024-01946-1},
url={https://doi.org/10.1007/s11075-024-01946-1}
}

@INPROCEEDINGS{Aida1,
  author={Ikeya, T. and Aida, M.},
  booktitle={2020 Eighth International Symposium on Computing and Networking Workshops (CANDARW)}, 
  title={Closed-Form Solutions of the Fundamental Equation That Describes User Dynamics in Online Social Networks}, 
  year={2020},
  volume={},
  number={},
  pages={204-210},
  doi={10.1109/CANDARW51189.2020.00048}}

@article{HHT,
author = {Hale, N. and Higham, N. J. and Trefethen, L. N.},
title = {Computing ${A}^\alpha, \log({A})$, and Related Matrix Functions by Contour Integrals},
journal = {SIAM Journal on Numerical Analysis},
volume = {46},
number = {5},
pages = {2505-2523},
year = {2008},
doi = {10.1137/070700607},

URL = { 
    
        https://doi.org/10.1137/070700607
    
    

},
eprint = { 
    
        https://doi.org/10.1137/070700607
    
    

}
}

@article{BG,
author = {Berljafa, M. and G{\"u}ttel, S.},
title = {Generalized Rational {K}rylov Decompositions with an Application to Rational Approximation},
journal = {SIAM Journal on Matrix Analysis and Applications},
volume = {36},
number = {2},
pages = {894-916},
year = {2015},
doi = {10.1137/140998081},

URL = { 
    
        https://doi.org/10.1137/140998081
    
    

},
eprint = { 
    
        https://doi.org/10.1137/140998081
    
    

}
}

@article{aida2,
author = {Ikeya, T. and Aida, M.},
title = {Derivation and characteristics of closed-form solutions of the fundamental equations for online user dynamics},
journal = {Concurrency and Computation: Practice and Experience},
volume = {35},
number = {14},
 pages = {},
doi = {https://doi.org/10.1002/cpe.6619},
url = {https://onlinelibrary.wiley.com/doi/abs/10.1002/cpe.6619},
eprint = {https://onlinelibrary.wiley.com/doi/pdf/10.1002/cpe.6619},
year = {2023}
}

@article {Boito,
    AUTHOR = {Boito, P. and Eidelman, Y. and Gemignani, L.},
     TITLE = {Computing the reciprocal of a {$\phi$}-function by rational
              approximation},
  JOURNAL = {Advances in Computational Mathematics},
    VOLUME = {48},
      YEAR = {2022},
    NUMBER = {1},
     PAGES = {Paper No. 1, 28},
      ISSN = {1019-7168},
   MRCLASS = {65F60},
  MRNUMBER = {4356485},
       DOI = {10.1007/s10444-021-09917-z},
       URL = {https://doi.org/10.1007/s10444-021-09917-z},
}
\end{document}